\documentclass[12pt]{amsart}
\usepackage[T1]{fontenc}
\usepackage{lmodern,fullpage,url,amssymb,mathtools,microtype}
\usepackage{enumitem,aliascnt,needspace,xcolor}
\usepackage[colorlinks,allcolors=red,backref]{hyperref}
\usepackage[noabbrev]{cleveref}

\newtheorem{theorem}{Theorem}[section]
\counterwithout{equation}{section}

\newaliascnt{proposition}{theorem}
\newtheorem{proposition}[proposition]{Proposition}
\aliascntresetthe{proposition}

\newaliascnt{lemma}{theorem}
\newtheorem{lemma}[lemma]{Lemma}
\aliascntresetthe{lemma}

\newaliascnt{corollary}{theorem}
\newtheorem{corollary}[corollary]{Corollary}
\aliascntresetthe{corollary}

\theoremstyle{definition}
\newaliascnt{definition}{theorem}

\aliascntresetthe{definition}

\theoremstyle{remark}
\newaliascnt{remark}{theorem}

\aliascntresetthe{remark}

\crefname{theorem}{theorem}{theorems}
\crefname{proposition}{proposition}{propositions}
\crefname{lemma}{lemma}{lemmas}
\crefname{corollary}{corollary}{corollaries}
\crefname{definition}{definition}{definitions}
\crefname{remark}{remark}{remarks}
\crefname{equation}{equation}{equations}

\newcommand{\F}{\mathbb{F}}

\newcommand{\Q}{\mathbb{Q}}

\newcommand{\Z}{\mathbb{Z}}
\newcommand{\rhobar}{{\overline{\rho}}}
\newcommand{\Qbar}{{\overline{\Q}}}
\newcommand{\Gal}{\text{Gal}}
\DeclareMathOperator{\GL}{GL}
\DeclareMathOperator{\SL}{SL}
\DeclareMathOperator{\PGL}{PGL}
\DeclareMathOperator{\Frob}{Frob}

\DeclareMathOperator{\tr}{tr}

\DeclareMathOperator{\Norm}{ Norm}
\DeclareMathOperator{\Cl}{Cl}
\DeclareMathOperator{\Disc}{Disc}
\newcommand{\cG}{\mathcal{G}}
\newcommand{\cD}{\mathcal{D}}
\newcommand{\cE}{\mathcal{E}}
\newcommand{\fq}{\mathfrak q}
\newcommand{\sym}[2]{\left(\frac{#1}{#2}\right)}
\theoremstyle{remark}
\newaliascnt{example}{theorem}
\newtheorem{example}[example]{Example}
\aliascntresetthe{example}
\crefname{example}{example}{examples}
\newcommand{\OO}{\mathcal O}
\newcommand{\la}{\lambda}

\newcommand{\cU}{\mathcal U}
\DeclareMathOperator{\diag}{diag}
\DeclareMathOperator{\lcm}{lcm}
\DeclareMathOperator{\rec}{rec}

\title[Asymptotic Fermat over real quadratic fields]{Asymptotic Fermat over almost all\\real quadratic fields}
\author{Nuno Freitas}
\address{Instituto de Ciencias Matem\'aticas, CSIC, Calle Nicol\'as Cabrera 13--15, 28049 Madrid, Spain}
\author{Alain Kraus}
\address{Sorbonne Universit\'e, Universit\'e Paris Cit\'e, CNRS, IMJ-PRG, F-75005 Paris, France}
\date\today
\hypersetup{pdftitle={Asymptotic Fermat over almost all real quadratic fields}}
\begin{document}

\begin{abstract}
We prove asymptotic Fermat's Last Theorem for a set of real quadratic fields of density one, improving upon the 5/6 density result of Freitas--Siksek.
\end{abstract}

\maketitle

\section{Introduction}

Let $K$ be a real quadratic field. The {\it asymptotic Fermat's Last Theorem over $K$} (asymptotic FLT) asserts that there is a bound $B_K$, depending only on~$K$, such that, for all primes~$p > B_K$, the Fermat equation only has trivial solutions over~$K$, that is,
\begin{equation}\label{eq:fermat}
 a^p+b^p+c^p=0,\qquad a,b,c\in K \quad \implies \quad abc=0.
\end{equation}

We order real quadratic fields by their squarefree radicands. Let
\[
 \mathbb N^{\mathrm{sf}}
 =\{d\ge 2:d\text{ is a squarefree integer}\},
\]
whose elements are in bijection with the real quadratic fields via
$d\mapsto\Q(\sqrt d)$. For a subset $\cU\subseteq\mathbb N^{\mathrm{sf}}$,
following Freitas--Siksek  \cite{FS}, we define the relative density of $\cU$ by
\[
 \delta_{\mathrm{rel}}(\cU)
 :=\lim_{X\to\infty}
 \frac{\#\{d\in\cU:d\le X\}}
      {\#\{d\in\mathbb N^{\mathrm{sf}}:d\le X\}},
\]
provided the limit exists.
In \cite[Theorems~2 and~4]{FS} the authors
proved the asymptotic FLT for a set of real quadratic fields of
relative density~$5/6$ and for a set of relative density one
assuming the
Eichler--Shimura conjecture in the case $d\equiv5\pmod8$. Our main result removes this assumption
from their density theorem.
\begin{theorem}\label{thm:main}
 The asymptotic FLT holds over $\Q(\sqrt d)$ for $d$ in a set
 $\cU$ with $\delta_{\mathrm{rel}}(\cU)=1$.
\end{theorem}
For the fields $\Q(\sqrt d)$ with $d>5$ and $d\equiv5\pmod8$, the only possible
exceptions in our criterion occur when three ramifies. Let $\cE$ consist
of the squarefree $d>5$ with $d\equiv5\pmod8$ admitting positive
divisors $u,v$ of $d$ (possibly equal) such that, with $w=\gcd(u,v)$,
\begin{equation}\label{eq:norms}
\begin{gathered}
 3\mid w,\qquad u\equiv v\equiv3\pmod4,\\
 u,v\text{ are norms from }\Q(\sqrt d),\qquad
 2w\text{ is a norm from }\Q(\sqrt{-d}).
\end{gathered}
\end{equation}

\begin{theorem}\label{thm:arithmetic}
Let $d>5$ be squarefree and $d\equiv5\pmod8$.
The asymptotic FLT holds over $K=\Q(\sqrt d)$ in each of the following cases:
\begin{enumerate}
\item The prime $3$ is unramified in $K$.
\item The prime $3$ ramifies in $K$ and $d\notin\cE$.
\end{enumerate}
Moreover, $\delta_{\mathrm{rel}}(\cE)=0$.
\end{theorem}
Following the modular method of~\cite{FS}, given a putative
nontrivial solution $(a,b,c)$ of
\cref{eq:fermat}, consider the Frey curve
$E_{a,b,c}:y^2=x(x-a^p)(x+b^p)$. Modularity and level lowering give a
congruence between its representation modulo $p$ and that of a
Hilbert newform~$f$ of parallel weight two, trivial character and
level belonging to a finite list
independent of~$p$. For sufficiently
large $p$, we can further assume that $\Q_f=\Q$, where $\Q_f$ is the field of coefficients of $f$. For each prime $\ell$,
we write $\rho_{f,\ell}:G_K\to\GL_2(\Q_\ell)$ for the associated
$\ell$-adic Galois representation, where $G_K=\Gal(\overline K/K)$.

The elimination step of the modular method, which consists in deriving a contradiction to the mod~$p$ congruence for all possible~$f$, is very challenging and often makes the method fail.
The strategy in~\cite{FS} is to associate an elliptic
curve $E_f$ to $f$ and to exclude it by studying
$S$-unit equations, where $S$ is the set of primes of $K$
above two.
When $d\equiv5\pmod8$, however, such forms can be principal series
at every finite prime, so the elliptic realization theorem used in
\cite{FS} does not apply, but the
existence of $E_f$ is still expected by the
Eichler--Shimura conjecture.

In this paper we develop a new approach to the elimination step,
working directly with the Galois representations of these
forms. We transfer properties of the Frey curve to $f$ using the
congruence modulo $p$, and then study $\rho_{f,2}$ and $\rho_{f,3}$. Their integral structure, local
behavior and global reciprocity give restrictions which can be
incompatible with the existence of $f$. This allows us to eliminate
forms without computing the full space of forms or knowing that they
arise from elliptic curves. Beyond bypassing Eichler--Shimura, the
argument thus provides a new way to approach the contradiction step
of the modular method, potentially applicable to other Diophantine
equations.

Our approach begins over a totally real field $K$. In \Cref{sec:modular}, the
congruence modulo $p$ controls the local types of $f$ and gives a
stable lattice in $\rho_{f,2}$ on which $G_K$ acts trivially modulo two.
In \Cref{sec:unramified}, we assume that $3$ is unramified and that
there is a unique prime above $2$, whose residue degree is prime to $3$.
With the inertia conditions supplied by the Frey curve, nonordinarity
above $3$ forces a quotient of the representation modulo three to cut
out an $S_3$-extension of $K$ with quadratic subfield $K(\zeta_3)$.
The extension over $K(\zeta_3)$ is ramified above $2$ and unramified
away from $2$, contrary to global reciprocity applied to $\zeta_3$.

In \Cref{sec:preparations}, we specialize to $K=\Q(\sqrt d)$ with
$d>5$ and $d\equiv5\pmod8$. The $S$-unit results of \cite{FS} force
$f$ to be principal series at the prime above $2$. If $3$ splits, the
Hecke eigenvalues above $3$ vanish and the cubic obstruction
applies. The analysis at two and descent to $\Q$ identify
the two off-diagonal characters of a suitable twist of $\rho_{f,2}$
modulo four with the characters of $K(\sqrt u)/K$ and $K(\sqrt v)/K$,
where $u,v$ are positive divisors of $d$ and norms from $K$. When $3$ is inert,
these norms force $a_{(3)}(f)=\pm6$, so the same obstruction applies because $f$ is
nonordinary at 3 (see~\Cref{sec:dyadic}). If $3$ ramifies, the square of
Frobenius at three and a calculation modulo eight give a third quadratic
character. Quadratic reciprocity then gives the norm from
$\Q(\sqrt{-d})$ in \cref{eq:norms} (see~\Cref{sec:representation}).
In \Cref{sec:analytic}, we use Watkins's estimate for the distribution
of Legendre symbols to show that $\cE$ has density zero. We prove
the main theorems in \Cref{sec:main-proofs}.

\subsection{AI declaration}

GPT-6.2 Sol and GPT-6.2 Astra models were used to develop, explore
and simplify mathematical arguments, check proofs, and revise the
exposition. ChatGPT was also used in preparing this version.

\section{The obstructing forms}\label{sec:modular}

For a number field $F$, write $G_F=\Gal(\overline F/F)$,
where $\overline F$ is a fixed algebraic closure, and denote by
$\OO_F$ its ring of integers and by $\Cl(F)$ its class group.
For a finite prime $\fq$ of $F$, let $F_\fq$ be the completion,
$\F_\fq$ the residue field and $v_\fq$ the normalized valuation.
We identify the decomposition group $D_\fq\subset G_F$ with
$G_{F_\fq}$ and write $I_\fq$ for its inertia subgroup. The absolute
Galois group of the residue field is $G_{\F_\fq}\simeq D_\fq/I_\fq$.
We write $\Frob_\fq\in D_\fq$ for a lift of arithmetic Frobenius
and $\Norm(\fq)=\#\F_\fq$ for the absolute norm of $\fq$.

When comparing decomposition groups for an extension $K/F$ and
primes $\nu\mid\fq$, we take a common algebraic closure and choose
compatible decomposition groups, so that
\[
 D_\nu=D_\fq\cap G_K,\qquad I_\nu=I_\fq\cap G_K.
\]
In this section and the next, $K$ is a totally real field.

Let $p$ be a prime. For a Hilbert newform $f$ over $K$ with field of coefficients $\Q_f$ and a prime $\lambda \mid p$ in $\Q_f$, we denote by
$\rho_{f,\lambda} : G_K \to \GL_2(\Q_{f,\lambda})$ its $\lambda$-adic representation. We write $\rhobar_{f,\lambda}$ for its reduction modulo~$\lambda$ which is well defined up to semisimplification.

\subsection{The modular method}\label{subsec:notation}
For a nontrivial solution $(a,b,c)$ of \cref{eq:fermat}, we set
\[
 \cG_{a,b,c}=a\OO_K+b\OO_K+c\OO_K.
\]
Since every ideal class in $\Cl(K)$ contains infinitely many prime ideals,
we fix for each class a prime ideal $\mathfrak m \nmid 6$ of minimal norm, and denote
by $\mathcal H$ the resulting set. We may rescale $(a,b,c)$ to have $\cG_{a,b,c}=\mathfrak m\in\mathcal H$ (see~\cite[Lemma~3.2]{FS}). By enlarging $p$, we can assume that $p$ is unramified in $K$ and coprime to all $\mathfrak m \in \mathcal H$.

We consider the classical Frey curve attached to $(a,b,c)$ defined by
\begin{equation}\label{eq:FreyCurve}
 E = E_{a,b,c} : y^2 = x(x-a^p)(x+b^p),
\end{equation}
and we write $\rho_{E,p}$ and $\rhobar_{E,p}$ for the representations
on its $p$-adic Tate module and its $p$-torsion, respectively.
The Frey curve is
semistable at all primes $\fq \nmid 2\mathfrak m$ and it has minimal discriminant
valuation divisible by $p$ at all
such~$\fq$ (see~\cite[Lemma~3.3]{FS}).
Apply \cite[Theorem~6]{FS} over the totally real
Galois closure $L$ of $K$, with $p$ unramified in $L$ and $(p-1)/2>[K:\Q]$.
The Frey curve remains semistable at primes above~$p$,
and irreducibility of $\rhobar_{E,p}$ over $L$ implies irreducibility over $K$. Since $K$ is totally real and $\rhobar_{E,p}$ is
odd, $\rhobar_{E,p}$ is absolutely irreducibile.
Moreover, standard irreducibility, modularity and level lowering results give that, for large enough $p$, we have
$\rhobar_{E,p}\simeq\rhobar_{f,\lambda}$ where
$f$ is of parallel weight~2, trivial character, level dividing
$\mathfrak m^2\prod_{\fq\mid2}\fq^{2+6v_\fq(2)}$ and $\lambda \mid p$ in $\Q_f$. See~\cite[Corollary~2.1, Theorems~6 and~7, and Lemma~3.3]{FS}.

There are only finitely many pairs $(\mathfrak m,f)$. Thus for large
$p$ we may assume that the pair occurs for arbitrarily large prime
exponents. We call such an $f$ an {\it obstructing form} for $\mathfrak m$.
Fix $\fq\nmid2\mathfrak m$. For arbitrarily large $p$,
$a_\fq(f)$ is congruent modulo $\lambda$ to $a_\fq(E)$ in the case
of good reduction and to $\pm(1+\Norm(\fq))$ otherwise. By the Hasse bound
this list is finite, so it contains $a_\fq(f)$. The Ramanujan bound
\cite[Theorem~1]{BlasiusRamanujan} excludes the last two values.
Hence $\Q_f=\Q$ by strong multiplicity one. The congruence
now reads
\begin{equation}\label{eq:FreyCong}
\rhobar_{E,p}\simeq\rhobar_{f,p}
\end{equation}
and, in particular, $\rhobar_{f,p}$ is also absolutely irreducible.

\subsection{Transferring properties from the Frey curve to~\texorpdfstring{$f$}{f}}
It is well known that when an obstructing form $f$ corresponds to an elliptic curve $E_f$, we can enlarge $p$ further and assume, after an isogeny, that $E_f$ has full $2$-torsion (see the proof of~\cite[Theorem~9]{FS}). The following is the analogous property that we need in the absence of Eichler--Shimura.

\begin{lemma}\label{lem:lattice}
Let $S$ be a finite set of primes in $K$ containing
the primes above~$2$. There is a finite set $\mathcal P$
of primes in $K$ such that $\mathcal P \cap S = \emptyset$ and any
continuous representation $R:G_K\to\GL_2(\Q_2)$ unramified outside $S$ with
$4\mid\det(1-R(\Frob_\fq))$ for every $\fq\in\mathcal P$ admits a stable
lattice with trivial reduction modulo two.
\end{lemma}

\begin{proof}
By compactness every such $R$ admits a stable lattice.
By Hermite--Minkowski and Chebotarev, choose $\mathcal P$ outside
$S$ meeting every Frobenius class in every Galois extension of degree
at most six unramified outside $S$. On any stable lattice, the image
modulo two has order at most two. Indeed, an element of order three in
$\GL_2(\F_2)$ has no nonzero fixed vector, contradicting the test at
a prime of $\mathcal P$.

If the image has order two, choose a basis $e_1,e_2$ in which
\[
 R(g)=\begin{pmatrix}1+2a_g&b_g\\2c_g&1+2d_g\end{pmatrix},
 \qquad a_g,b_g,c_g,d_g\in\Z_2.
\]
Modulo two, $b,c$ are additive characters with $b\ne0$. Their joint
image has order at most four, so every pair in the image occurs on $\mathcal P$.
Since $\det(I-R(g))\equiv-2b_gc_g\pmod4$, the pair $(1,1)$ is absent.
A subspace of $\F_2^2$ projecting onto both coordinates contains
$(1,1)$, so $c=0$ modulo two. The lattice with basis $e_1,2e_2$
has the required property.
\end{proof}

\begin{corollary}\label{cor:mod2trivial}
Let $f$ be an obstructing form.
Then $\rho_{f,2}$ admits a stable lattice $T$ on which
$G_K$ acts trivially modulo two.
Moreover, we have
 \begin{equation}\label{eq:trace-mod4}
 a_\fq(f)\equiv1+\Norm(\fq)\pmod4\qquad\text{for all }\fq\nmid2\mathfrak m.
\end{equation}
In particular, $a_\fq(f)=0$ if $\Norm(\fq)=3$.

\end{corollary}
\begin{proof}
For each $\fq\nmid2\mathfrak m$, choose a Frey curve $E$ with good
reduction $\overline E$ at $\fq$ and $a_\fq(E)=a_\fq(f)$ as in
\Cref{subsec:notation}. Since $E$ has full $2$-torsion, we have
\[
 \det(I-\rho_{f,2}(\Frob_\fq))
 =1+\Norm(\fq)-a_\fq(f)=\#\overline E(\F_\fq)\equiv0\pmod4.
\]
Thus \cref{eq:trace-mod4} holds and \Cref{lem:lattice} applies with
$S$ the set of primes dividing $2\mathfrak m$. The Weil bound gives
the last assertion.
\end{proof}

We use the terminology of~\cite[\S2.5]{CFF} for inertial types and
shall use local--global compatibility
(see~\cite[(1) and Theorem~1]{Skinner}) throughout this paper.
In particular, the inertial type of
$\rho_{f,\ell}$ at $\fq$ is independent of $\ell$.
For $\fq\nmid\ell$, the image $\rho_{f,\ell}(I_\fq)$ is finite
if and only if $f$ is principal series or supercuspidal at $\fq$.
For $\fq\mid\ell$, the representation
$\rho_{f,\ell}|_{D_\fq}$ is potentially semistable
with Hodge--Tate weights $0,1$ at every embedding
of $K_\fq$.

The following result transfers the inertial types of $E=E_{a,b,c}$ to~$f$.

\begin{proposition}\label{prop:modular}
Let $f$ be an obstructing form as in \cref{eq:FreyCong}.
For sufficiently large $p$ the following hold.
\begin{enumerate}[label=\textup{(\roman*)}]
\item We have $\rho_{f,p}|_{I_\mathfrak m} \simeq \chi|_{I_\mathfrak m} \oplus \chi|_{I_\mathfrak m}$ where $\chi$ is a ramified quadratic character of $D_\mathfrak m$.
In particular, $f$ is principal series at $\mathfrak m$
of conductor $\mathfrak m^2$.
\item Let $\fq\mid2$ be a prime in $K$.
\subitem a) If $v_\fq(a),v_\fq(b),v_\fq(c)$ are not all equal,
then $f$ is a twist of Steinberg at~$\fq$.
\subitem b) If $v_\fq(a)=v_\fq(b)=v_\fq(c)$, then
$f$ is either principal series or supercuspidal at $\fq$ and
$(\rho_{f,p}\otimes\Qbar_p)|_{I_\fq}
\simeq
(\rho_{E,p}\otimes\Qbar_p)|_{I_\fq}$.
\subitem c) In case b), the order of $\rho_{f,p}(I_\fq)$ is divisible
by three exactly when $3\nmid v_\fq(2)$. If the order is divisible
by three and $f$ is principal series at $\fq$, then
\[
 (\rho_{f,p}\otimes\Qbar_p)|_{I_\fq}
 \simeq \eta\otimes(\delta\oplus\delta^{-1}),
\]
where $\delta$ is a cubic character of $I_\fq$ and $\eta$ is the
restriction to $I_\fq$ of a character of $D_\fq$ of order at most two.
\end{enumerate}
\end{proposition}
\begin{proof}
Put $S=\{\fq:\fq\mid2\mathfrak m\}$. If $f$ is a twist of
Steinberg at $\fq\in S$, then its component there is discrete series.
Since $\Q_f=\Q$, \cite[Theorem~8(b)]{FS} supplies an elliptic curve
$E_f/K$ of conductor equal to the level of $f$ and with the same
$L$-function. By local--global compatibility $E_f$ has potentially
multiplicative reduction at $\fq$, so $v_\fq(j(E_f))<0$. Choose one such curve for each $f$. There are
finitely many $f$ and $\fq$, so \cite[Lemma~3.4]{FS} gives
$p\mid\#\rhobar_{f,p}(I_\fq)$ at every such place once $p$ exceeds
the absolute values of these negative valuations.

For $p>3$ a finite subgroup of $\GL_2(\Q_p)$ has order prime to $p$,
since a primitive $p$th root of unity has degree $p-1$ over $\Q_p$.
Its reduction is therefore faithful. At $\mathfrak m$, let $\pi$ be a uniformizer. Since $p$ is odd,
the quadratic twist of $E$ by $\pi$ is isomorphic over $K_{\mathfrak m}$
to the Frey curve $E_{a/\pi,b/\pi,c/\pi}$. As $\cG_{a,b,c}=\mathfrak m$, the triple $(a/\pi,b/\pi,c/\pi)$ is integral at $\mathfrak m$ and at least two of its entries are units. Since $\mathfrak m\nmid 2$, the resulting model has either unit discriminant or unit $c_4$, so is minimal and semistable. Its discriminant is $16(abc/\pi^3)^{2p}$, whose valuation is divisible by $p$.
Thus the residual inertia in \cref{eq:FreyCong} acts by the
ramified quadratic character $\chi_\pi$. The preceding paragraph
excludes a twist of Steinberg. The finite inertia of $f$ consequently
has order two, and its nonidentity element is $-I$ since the
determinant is unramified. Twisting by $\chi_\pi$ leaves an
unramified Weil representation with zero monodromy. This gives
principal series and conductor exponent two, proving~(i).

At $\fq\mid2$, unequal valuations give
$p\mid\#\rhobar_{E,p}(I_\fq)$ by the proof of \cite[Lemma~3.7]{FS}.
By \cref{eq:FreyCong} the inertia of $f$ is infinite, proving~(ii)(a).
Equal valuations give potentially good reduction by the same calculation.
Then the residual inertia has order prime to $p$, so the first
paragraph excludes a twist of Steinberg for $f$. Both finite
inertia actions reduce faithfully to the same group. On this group
their eigenvalues are the unique lifts of the residual eigenvalues
to roots of unity of order prime to $p$. Their characters therefore
agree, proving~(ii)(b).

In case b), write $t=v_\fq(a)=v_\fq(b)=v_\fq(c)$. The Frey
discriminant has valuation $4v_\fq(2)+6pt$. By
\cite[Lemma~3.6]{FS}, the common inertia image has order divisible
by three exactly when $3\nmid v_\fq(2)$. Assume that its order is
divisible by three and that $f$ is principal series. The inertia
image is cyclic, with inverse characters since the determinant
is unramified. By compatibility the same cyclic group occurs in
$\rho_{f,3}$ and embeds in $\SL_2(\F_3)$ since $1+3M_2(\Z_3)$
is torsion-free. A generator has a single Jordan block with
eigenvalue $1$ or $-1$, hence has order three or six. If
$\theta$ is either inertia
character, $\theta^3$ is a character of the local units by the
principal series description. Assigning the value one to a
uniformizer extends it to a character $\eta$ of $D_\fq$ of order
at most two. Then $\delta=\theta(\eta|_{I_\fq})^{-1}$ has order
three, proving~(ii)(c).
\end{proof}
\begin{corollary}\label{cor:elliptic}
Let $f$ be an obstructing form. Suppose it corresponds to an elliptic curve~$E_f$. Then, for sufficiently large $p$, the following hold.

a) We may assume, after an isogeny, that $E_f$ has full $2$-torsion.

b) $E_f$ has good reduction at every odd prime other than
$\mathfrak m$, where it has additive, potentially good reduction.

c) Let $\fq\mid2$. If the $\fq$-adic valuations of $a,b,c$ are not all equal, then $v_\fq(j(E_f))<0$.
Otherwise, $v_\fq(j(E_f))\geq0$, and
$3\nmid v_\fq(j(E_f))$ if $3\nmid v_\fq(2)$.
\end{corollary}
\begin{proof}
Part a) follows from \Cref{cor:mod2trivial} after an
isogeny.
The level of $f$ gives good reduction away from $2\mathfrak m$.
At $\mathfrak m$, \Cref{prop:modular}(i) gives conductor exponent
two. Twisting $E_f$ locally by the character $\chi$ in that
proposition makes its Tate module unramified, so the twist has
good reduction by the Néron--Ogg--Shafarevich criterion.

The assertions in c) concerning the sign of
$v_\fq(j(E_f))$ follow from \Cref{prop:modular}(ii)(a)
and (b), since potentially multiplicative reduction
corresponds to a twist of Steinberg.
Finally, in the potentially good reduction case,
if $3\nmid v_\fq(2)$, then \Cref{prop:modular}(ii)(c)
and~\cite[Lemma~3.6]{FS} give
$3\nmid v_\fq(\Delta(E_f))$.
Moreover, $j(E_f)\neq0$. Indeed, since $E_f$ has all its points of order two
rational and $K$ is totally real, a Legendre parameter $\lambda\in K$
satisfies $1-\lambda+\lambda^2=(\lambda-\tfrac12)^2+\tfrac34>0$
at every real embedding.
Since $j(E_f)=c_4(E_f)^3/\Delta(E_f)$, we obtain
$3\nmid v_\fq(j(E_f))$.
\end{proof}

\section{The cubic reciprocity obstruction}\label{sec:unramified}
We continue to work over a totally real field $K$.

\begin{lemma}\label{lem:cubic-reciprocity}
Let $K$ be a totally real field with a unique prime $\la$ above
$2$ of residue degree $f_2$ prime to $3$. Put $M=K(\zeta_3)$,
where $\zeta_3$ has order three. There is no $S_3$-extension
$F/K$ with quadratic subfield $M$ such that $F/M$ is unramified
at every finite prime away from $2$ and ramified at a prime
above $2$.
\end{lemma}
\begin{proof}
Since $F/K$ is Galois, the cyclic cubic extension $F/M$
is ramified at every prime $w\mid\la$ of $M$, hence totally
ramified there. Fix such a prime $w$. Local reciprocity
gives a surjection
$\rec_w:\mathcal O_{M_w}^{\times}
\to \Gal(F/M)$.
The unit group of $M_w$ decomposes as
$\mathcal O_{M_w}^{\times}
\simeq\mu_{2^h-1}\times(1+\mathfrak m_w)$ where
$h=\lcm(2,f_2)$ (since $M=K(\zeta_3)$)
and the second factor is pro-$2$.
Since $3\nmid f_2$, we have $v_3(2^h-1)=1$.
Thus $\rec_w$ is nontrivial on $\mu_3$,
so $\rec_w(\zeta_3)\ne1$.

If there are two primes $w,w'$ above $\la$, the
nontrivial automorphism of $M/K$ interchanges them.
Since $\Gal(F/K)\simeq S_3$ and this automorphism
also inverts $\zeta_3$, equivariance of local
reciprocity gives
$\rec_w(\zeta_3)=\rec_{w'}(\zeta_3)$.

At every finite prime $v\nmid2$, the extension $F/M$
is unramified, so the local Artin map is trivial on units.
In particular, $\rec_v(\zeta_3)=1$.
Since $M$ is totally imaginary, the local Artin maps
at the infinite places are also trivial.
Global reciprocity applied to the principal idele
defined by $\zeta_3\in M^\times$ gives (see~\cite[Chapter~VI, \S5]{Neukirch})
\[
1=\prod_v\rec_v(\zeta_3)
 =\prod_{w\mid\la}\rec_w(\zeta_3),
\]
where the first product runs over all places of $M$.
The second product is nontrivial, a contradiction: there are
one or two primes above $\la$, and in the latter case their
Artin symbols are equal and have order three.
\end{proof}

Recall that a Hilbert newform $f$ with rational coefficients, parallel weight two and level prime to $3$ is ordinary at $\fq\mid3$ if
$a_\fq(f)$ is a $3$-adic unit, and nonordinary otherwise.
The representation $\rho_{f,3}$ is crystalline
at $\fq$, with Hodge--Tate weights $0,1$.
When $3$ is unramified in $K$, nonordinarity is
equivalent to the absence of unit crystalline Frobenius
eigenvalues. We formulate the following obstruction
for general crystalline representations satisfying
this condition.

\begin{proposition}\label{prop:unramified}
Let $K$ be a totally real field in which $3$ is unramified. Suppose
$K$ has a unique prime $\la$ above $2$, of residue degree prime to $3$.
Then there is no continuous representation $\rho:G_K\to\GL_2(\Q_3)$
with cyclotomic determinant satisfying the following conditions.
\begin{enumerate}[label=\textup{(\roman*)}]
\item At every $\fq\mid3$, the representation $\rho$ is crystalline
with Hodge--Tate weights $0,1$ at all embeddings, and none of its
crystalline Frobenius eigenvalues is a unit.
\item For every finite prime $\fq\nmid6$, the image $\rho(I_\fq)$
consists of scalar matrices.
\item The image $\rho(I_\la)$ is finite and its order is divisible by $3$.
\end{enumerate}
\end{proposition}
\begin{proof}
Choose a $G_K$-stable $\Z_3$-lattice $T$ and write $\rhobar$ for its
reduction. At $\fq\mid3$, by (i) and
\cite[Theorem~3.5(iii) and Remark~3.6]{Gunton}, $T$ is the Tate
module of a $3$-divisible group over $\OO_{K_\fq}$ of height two
and dimension one \cite[Corollary~2 to Theorem~3]{Tate}.
It is connected since a nonzero \'etale quotient would give a unit
crystalline Frobenius eigenvalue. The three-torsion of its
formal group realizes $T/3T$. Since $K_\fq/\Q_3$ is unramified,
Serre's theorem \cite[\S1.9]{SerreTorsion} gives
\[
 \rhobar|_{I_\fq}\otimes_{\F_3}\F_9\simeq \omega_2\oplus\omega_2^3,
\]
where $\omega_2$ is a fundamental character of level two.
In particular $\rhobar(I_\fq)$ is cyclic of order eight.

The action of $\GL_2(\F_3)$ on the three partitions of
$\mathbb P^1(\F_3)$ into pairs gives a quotient $S_3$ with kernel
of order eight and sign equal to the determinant, since
$\PGL_2(\F_3)=S_4$ and $\mathrm{PSL}_2(\F_3)=A_4$.
At $\la$, reduction is faithful on $\rho(I_\la)$ since
$1+3M_2(\Z_3)$ is torsion-free. Thus the image in $S_3$ contains
a three-cycle by (iii). The sign is cyclotomic and nontrivial, so
we obtain an $S_3$-extension with quadratic subfield $M=K(\zeta_3)$.
The cubic extension over $M$ ramifies above two. At primes
above three, its inertia groups lie in $A_3$ and have order dividing
eight, so are trivial. At the other odd primes, scalar inertia maps
to the identity by (ii). This contradicts \Cref{lem:cubic-reciprocity}.
\end{proof}

\begin{corollary}\label{cor:equal-three}
Let $K$ be totally real with a unique prime $\la$ above $2$ and with $3$
completely split. Suppose that $3\nmid[K:\Q]$ or that the residue degree
of $\la$ is one. For sufficiently large~$p$, there is no nontrivial
solution $(a,b,c)$ of \cref{eq:fermat} with
$v_\la(a)=v_\la(b)=v_\la(c)$.
\end{corollary}
\begin{proof}
Suppose first that the residue degree of $\la$ is one.
Divide the triple $(a,b,c)$ by an element having valuation at
$\la$ equal to $v_\la(a)=v_\la(b)=v_\la(c)$.
Reduction of \cref{eq:fermat} then gives
$1+1+1=0$ in~$\F_2$, a contradiction.

We now assume $3\nmid[K:\Q]$, so both
$v_\la(2)$ and the residue degree of $\la$ are prime to three.

Suppose $(a,b,c)$ exists as in the statement, and
let $f$ be the obstructing form of \Cref{subsec:notation}.
Since $3$ splits completely,
\Cref{cor:mod2trivial} gives $a_\fq(f)=0$ for all $\fq\mid3$.
Thus $f$ is nonordinary at these primes, and
$\rho_{f,3}$ satisfies \Cref{prop:unramified}(i).
Condition (ii) follows from the level and
\Cref{prop:modular}(i), while condition (iii)
follows from \Cref{prop:modular}(ii)(b) and~(c).
This contradicts \Cref{prop:unramified}, so no such
Fermat solution exists.
\end{proof}

\section{Preparations for the quadratic case}\label{sec:preparations}
From now on let $K=\Q(\sqrt d)$ with $d>5$ squarefree and
$d\equiv5\pmod8$. Thus $\la=(2)$ is the unique prime above two and
$K_\la/\Q_2$ is unramified quadratic, so $v_\la(2)=1$.

\begin{proposition}\label{prop:principal}
Let $f$ be an obstructing form associated with a nontrivial
solution $(a,b,c)$ of \cref{eq:fermat}, for sufficiently
large $p$. Then $f$ is principal series at both
$\la$ and $\mathfrak m$. Moreover,
\[
v_\la(a)=v_\la(b)=v_\la(c).
\]
\end{proposition}
\begin{proof}
By \Cref{prop:modular}(i), $f$ is principal series
at $\mathfrak m$.

Suppose that $f$ is not principal series at $\la$.
By \Cref{prop:modular}(ii), its local component at $\la$
is a twist of Steinberg or supercuspidal, so it belongs to the
discrete series. Since $f$ has parallel weight two and
$\Q_f=\Q$, \cite[Theorem~8(b)]{FS} supplies an elliptic curve
$E_f/K$ with the same $L$-function as $f$ and conductor equal to
its level.
By \Cref{cor:elliptic}(a) and (b), we may take $E_f$ with full
$2$-torsion and $j(E_f)$ integral at every odd prime, including
$\mathfrak m$. For a Legendre parameter $t$ of $E_f$, the
formula for $j$ in \cite[\S5]{FS} gives $v_\fq(j(E_f))<0$
at an odd prime $\fq$ if either $t$ or $1-t$ fails to be a unit
there. Thus $t$ and $1-t$ are dyadic $S$-units.
By~\cite[Lemma~6.5 and Table~1]{FS}, the pair
$(t,1-t)$ belongs to the orbit of $(2,-1)$.
Thus $j(E_f)=1728$ and $v_\la(j(E_f))=6$.
Since $v_\la(2)=1$, \Cref{cor:elliptic}(c) gives either
$v_\la(j(E_f))<0$ or $3\nmid v_\la(j(E_f))$, a contradiction.
Hence $f$ is principal series at $\la$, and
the equality of valuations follows from
\Cref{prop:modular}(ii)(a).
\end{proof}

\begin{corollary}\label{cor:split-three}
If $3$ splits in $K$, then the asymptotic FLT holds over $K$.
\end{corollary}
\begin{proof}
This follows immediately from \Cref{cor:equal-three} and \Cref{prop:principal}.
\end{proof}

To treat the cases where $3$ is inert or ramified in $K$,
we shall study the quadratic characters arising from the
off-diagonal entries of $\rho_{f,2}$ modulo four and show
that they descend to $\Q$. To this end, we first choose a suitable
basis of $T$ and normalize $\rho_{f,2}$ by a quadratic twist.

\begin{lemma}\label{lem:normalization}
Let $f$ be as in \Cref{prop:principal} and fix a real conjugation $s_0$.
There is a basis $e_1,e_2$ of the lattice $T$ of \Cref{cor:mod2trivial}
and a character $\chi:G_K\to\{\pm1\}$ such that $R=\rho_{f,2}\otimes\chi$
is unramified at every odd prime, $R(s_0)=\diag(1,-1)$ and
\[
 R(h)\equiv
 \begin{pmatrix}1&2\beta(h)\\2\gamma(h)&\det R(h)\end{pmatrix}
 \pmod4
 \qquad\text{for }h\in G_K,
\]
where $\beta,\gamma:G_K\to\F_2$ are additive characters.
\end{lemma}
\begin{proof}
Put $J=\rho_{f,2}(s_0)$. Since $J\equiv I\pmod2$ and $\det J=-1$,
the projectors $(I\pm J)/2$ split $T$ into two lines. Choose generators
$e_1,e_2$ in this order. The upper left entry of $\rho_{f,2}$ is multiplicative
modulo four since the off-diagonal entries are even. Its reduction
defines $\chi$ via $(\Z/4\Z)^\times=\{\pm1\}$. This character cancels the
scalar inertia at $\mathfrak m$ by \Cref{prop:modular}(i) and is
unramified at every other odd prime. Now $R_{11}\equiv1\pmod4$,
$\det R$ is cyclotomic and $(R-I)/2$ is additive modulo two.
\end{proof}

Fix $f,T,R$ and this basis as in \Cref{lem:normalization}.
For $A\in K^\times$ let $\chi_A:G_K\to\F_2$ denote the character
of $K(\sqrt A)/K$. For rational $A$ we also use $\chi_A$ on $G_\Q$.

\begin{lemma}\label{lem:dyadic-markings}
The two off-diagonal characters $\beta,\gamma$ of
\Cref{lem:normalization} are ramified at $\la$.
If $A\in K^\times$ represents either character, so that
$\chi_A\in\{\beta,\gamma\}$, then $v_\la(A)$ is even.
In particular, for a squarefree integer $A$ representing either
character, we have $A\equiv3\pmod4$.
\end{lemma}
\begin{proof}
Set $k=K_\la$.
Since $k/\Q_2$ is unramified quadratic, we have
$\mu_3\subset k$. Thus $L=k(\sqrt[3]{2})$ is cyclic
and totally ramified of degree three.
We first determine a quadratic twist of $\rho_{f,2}|_{G_k}$
which is crystalline over $L$. By \Cref{prop:principal} and
\Cref{prop:modular}(ii)(c), the form $f$ is principal
series at~$\la$ with inertial type
$\eta|_{I_\la}\otimes(\delta\oplus\delta^{-1})$,
where $\eta$ is a character of $G_k$ of order at most two
and $\delta$ is a cubic character of $I_\la$.
Since tame inertia has a unique quotient of order three,
we have $\delta|_{I_L}=1$. As $f$ is principal series
at $\la$, it follows that
\[
 \rho':=\rho_{f,2}|_{G_k}\otimes\eta
\]
is crystalline over $L$ with Hodge--Tate weights $0,1$.

Give $T$ the twisted action of $V=\rho'$. By
\cite[Theorem~3.5(iii) and Remark~3.6]{Gunton} this lattice over $L$
is the Tate module of a $2$-divisible group $G/\OO_L$ of height two
and dimension one.
If $G$ had a nonzero
\'etale quotient, the inertia coinvariants $V_{I_L}$ would be nonzero.
They form a $G_k$-quotient since $I_L$ is normal in $G_k$, and have
dimension at most one since $\det V$ is cyclotomic and ramified over $L$.
On a one-dimensional quotient, $I_k/I_L$ acts trivially since its order is three
and $\Q_2^\times$ has no element of order three. This would give the
inertial type $\delta\oplus\delta^{-1}$ a trivial quotient, by exactness
of the Weil--Deligne functor on potentially semistable representations.
Thus $G$ is connected. We use the associated one-dimensional
formal group over $\OO_L$ \cite[\S2.2, Proposition~1]{Tate}.
Write $x(P)$ for the parameter of a point $P$ of this group and
$\mathcal F(X,Y)$ for its addition law. The identities
$\mathcal F(X,0)=X$ and $\mathcal F(0,Y)=Y$ give
\[
 \mathcal F(X,Y)=X+Y+XYH(X,Y),\qquad H\in\OO_L[[X,Y]].
\]
The series $[2](X)=\mathcal F(X,X)$ has linear term $2X$. Its
reduction has first nonzero term in degree four, since its kernel
on the special fibre has length four by the height condition.

First consider the three nonzero points of $G[2]$. Their parameters
are the roots of $[2](X)/X$ of positive valuation.
By Weierstrass preparation this series is a unit times a monic
cubic. The constant term of the cubic has valuation $v_L(2)=3$,
since the series has constant term $2$. All three roots lie in $L$
because $\rho'$ acts trivially on $T/2T$. Their valuations are
positive integers summing to three, so each has valuation one.

Now fix a nonzero $P\in G[2]$. The series $[2](X)-x(P)$ also
starts in degree four after reduction. Its Weierstrass polynomial
is an Eisenstein quartic, since its constant term has valuation
one. Its roots are the parameters of the four halves of $P$.
Consequently a half $Q$ generates a totally ramified extension
$E_P=L(x(Q))$ of degree four. Since the other halves are the sums
of $Q$ and the rational points of $G[2]$, their parameters also
lie in $E_P$. The map $\sigma\mapsto\sigma Q-Q$ thus identifies
$\Gal(E_P/L)$ with $G[2]$.

Under $G[4]\simeq T/4T$, take $Q=e_2\pmod{4T}$ and $P=2Q$.
For $\sigma\in G_L$, the first coordinate of $\sigma Q-Q$ in
$2T/4T\simeq T/2T$ is $\beta(\sigma)$. Indeed, it is the upper
right entry of the matrix of $\rho'(\sigma)$ divided by two and
reduced modulo two. The twist relating $\rho'$ and $R|_{G_k}$
multiplies the entries by signs, which are one modulo two.
Taking $Q=e_1\pmod{4T}$
gives $\gamma(\sigma)$ as the second coordinate. Thus each character
cuts out a ramified quadratic subfield $M/L$ of the corresponding
$E_P$, so in particular each is ramified at $\la$.

For distinct halves $Q,Q'$ of $P$, put $P_0=Q'-Q$, a nonzero
point of $G[2]$. The addition law gives
\[
 x(Q')-x(Q)=x(P_0)\bigl(1+x(Q)H(x(Q),x(P_0))\bigr).
\]
The second factor is a unit, so every pairwise difference has
valuation one. The Eisenstein polynomial gives the integral basis
$1,x(Q),x(Q)^2,x(Q)^3$, so the discriminant of $E_P/L$ has
valuation $2\binom42=12$. The discriminant formula in the tower
$E_P/M/L$ gives
\[
 2v_L(\Disc(M/L))\le 12.
\]
If $M=L(\sqrt A)$ and $v_\la(A)$ is odd, then $v_L(A)=3v_\la(A)$
is odd. Multiplying by an $L$-square, we can assume $v_L(A)=1$.
Then $X^2-A$ is Eisenstein and its discriminant $4A$ has
valuation seven, which is impossible. Finally, a squarefree
integer $A$ with even dyadic valuation is odd. If $A\equiv1\pmod4$,
the polynomial $Y^2-Y+(1-A)/4$ is separable modulo two,
so the local extension would be split or unramified.
\end{proof}

\begin{lemma}\label{lem:descent}
There are positive divisors $u,v$ of $d$, both norms from $K$ and
both congruent to three modulo four, with
$\beta=\chi_u|_{G_K}$ and $\gamma=\chi_v|_{G_K}$.
\end{lemma}
\begin{proof}
We first lift each character to obtain a representative with controlled
valuations. Put $D=\det R\pmod{4}$. For $x=\beta,\gamma$ take, respectively,
\[
 t=D^{-1}R_{12}/2\quad\text{or}\quad t=R_{21}/2
 \qquad\text{in }\Z/4\Z.
\]
Since $R_{11}\equiv1$ and $R_{22}\equiv D$ modulo four, multiplication
gives $t(hh')=t(h)+D(h)t(h')$. As $D$ describes the action on
$i=\sqrt{-1}$, Hilbert's Theorem~90 gives $i^{t(h)}=h(\alpha)/\alpha$
for some $\alpha\in\overline K^\times$. Thus $A=\alpha^4\in K^\times$
and $x=\chi_A$ since $h(\alpha^2)/\alpha^2=(-1)^{x(h)}$.
At every odd prime $\fq$, inertia fixes $\alpha$
since $R$ is unramified, so $4\mid v_\fq(A)$. At $\la$ the valuation
is even by \Cref{lem:dyadic-markings} and the residue degree is two.
Consequently
\[
 N(A)=\pm r^4,\qquad N=\Norm_{K/\Q},\quad r\in\Q_{>0}.
\]

Suppose first that the sign is positive. As $x(s_0)=0$, $A$ is totally
positive. The identity
\[
 A\,N(A+r^2)=r^2(A+r^2)^2
\]
shows that $x$ is represented by the positive squarefree integer $w$
in the rational square class of $N(A+r^2)$. In particular $w$ is a
norm, since rational squares are norms. It is $3\pmod{4}$ by
\Cref{lem:dyadic-markings}. Every odd prime not dividing $d$ has
ramification index one in $K$, so its valuation on $w$ has the
same parity as that of $A$ at a prime above it. Hence
$w\mid d$.

At the second real
place choose a conjugation $s_1$. The upper left entry of $R(s_1)^2=I$
gives $1\equiv R_{11}(s_1)^2+4\beta(s_1)\gamma(s_1)\pmod8$. Since an odd
square is $1\bmod8$, we have $\beta(s_1)\gamma(s_1)=0$ in $\F_2$.
Both characters vanish at $s_0$, so one vanishes at both real places.
For this character the norm sign is positive, so we obtain such
a $w$. Some prime $q\equiv3\pmod4$ divides $w$, hence ramifies
in $K$. A unit norm at $q$ is a square modulo $q$, so $-1$ is
not a norm. This excludes the negative sign for the other character,
since it would give $N(A/r^2)=-1$.
\end{proof}

\section{Three is inert in \texorpdfstring{$\Q(\sqrt{d})$}{Q(sqrt(d))}}\label{sec:dyadic}

We keep the notation from the previous section and
assume that $3$ is inert in $K = \Q(\sqrt{d})$.

\begin{proposition}\label{cor:inert-three}
Let $f$ be an obstructing form.
Then $a_{(3)}(f)=\pm6$.
\end{proposition}

\begin{proof}
Let $u,v$ be the divisors of $d$ given by
\Cref{lem:descent}. Since $3$ is inert in $K$,
we have $3\nmid d$ and hence $3\nmid uv$.
Since $\F_3^\times\subset(\F_9^\times)^2$, the elements
$u$ and $v$ are squares in $K_{(3)}^\times$ by Hensel's
lemma. Thus $\chi_u$ and $\chi_v$ are trivial on $D_{(3)}$.
In particular, for $g=\Frob_{(3)}$, we have
$\beta(g)=\gamma(g)=0$.
Since $\det R(g)=9$, we obtain
\[
 R(g)\equiv
 \begin{pmatrix}
 1&2\beta(g)\\
 2\gamma(g)&\det R(g)
 \end{pmatrix}
 \equiv I\pmod4.
\]
Therefore
\[
0\equiv\det(I-R(g))
=1-\tr R(g)+\det R(g)
=10-\tr R(g)\pmod{16}.
\]
Finally, from $\tr R(g)=\chi(g)a_{(3)}(f)$,
the Ramanujan bound gives $|\tr R(g)|\leq6$.
Together with the previous congruence this implies
$\tr R(g)=-6$, proving the result.
\end{proof}
\begin{corollary}\label{cor:inert-three-flt}
If $3$ is inert in $K$, the asymptotic FLT holds over $K$.
\end{corollary}
\begin{proof}
Suppose there is a nontrivial solution of
\cref{eq:fermat} for sufficiently large $p$ and let
$f$ be the corresponding obstructing form.
By \Cref{cor:inert-three}, we have $a_{(3)}(f)=\pm6$,
so $f$ is nonordinary at $(3)$.
Thus $\rho_{f,3}$ satisfies \Cref{prop:unramified}(i).
Condition (ii) follows from the level of $f$ and
\Cref{prop:modular}(i), while condition (iii) follows from
\Cref{prop:principal} and \Cref{prop:modular}(ii)(c).
This contradicts \Cref{prop:unramified}, completing the proof.
\end{proof}

\section{Three is ramified in \texorpdfstring{$\Q(\sqrt{d})$}{Q(sqrt(d))}}\label{sec:representation}

We keep the notation from \Cref{lem:descent} and assume that $3$
ramifies in $K=\Q(\sqrt d)$. Thus $3\mid d$, $d\equiv21\pmod{24}$,
and the unique prime $\nu$ above three has norm three.
Let $f$ be an obstructing form.
We shall show that $d\in\cE$.

Let $u,v$ be as in \Cref{lem:descent} and put $w=\gcd(u,v)$.
We shall use the upper left entry of $R$ modulo eight to show that
$3\mid w$ and $2w$ is a norm from $\Q(\sqrt{-d})$.
For $h\in G_K$ put $a(h)=(R_{11}(h)-1)/4\bmod2$. Multiplication
of matrices gives
\begin{equation}\label{eq:upperleft}
 a(hh')=a(h)+a(h')+\beta(h)\gamma(h')\qquad\text{for }h,h'\in G_K.
\end{equation}

For every prime $q\mid d$ and $\epsilon\in\{1,-1\}$, we have
\begin{equation}\label{eq:local-norm-classes}
 \Norm_{\Q_q(\sqrt{\epsilon d})/\Q_q}
      \bigl(\Q_q(\sqrt{\epsilon d})^\times\bigr)
 =\Q_q^{\times2}\cup(-\epsilon d)\Q_q^{\times2}.
\end{equation}
Indeed, the extension is ramified quadratic and $q$ is odd,
so the norm of a unit is a square in $\Q_q^\times$ by reduction
modulo $q$ and Hensel's lemma. Moreover, $\sqrt{\epsilon d}$
is a uniformizer whose norm is $-\epsilon d$.

For $q\mid d$, put $x=v_q(u)$ and $y=v_q(v)$. Since $u,v$ are
norms from $K$, it follows from \cref{eq:local-norm-classes} that on
$D_q$ we have
\begin{equation}\label{eq:local-characters}
 \chi_u=x(\chi_{-1}+\chi_d),\qquad \chi_v=y(\chi_{-1}+\chi_d).
\end{equation}
By \Cref{cor:mod2trivial}, $a_\nu(f)=0$. Thus for $F=\Frob_\nu$
we have $\tr R(F)=0$ and $\det R(F)=3$, so $R(F^2)=-3I$.
As $\chi_{-1}(F)=1$, \cref{eq:upperleft,eq:local-characters} give
\[
 1=a(F^2)=\beta(F)\gamma(F)=v_3(u)v_3(v)\pmod2.
\]
In particular, $3\mid w$.

\begin{lemma}\label{lem:third-character}
There is a positive squarefree divisor $r$ of $2d$ such that
\begin{equation}\label{eq:outside-square}
 \chi_r(\sigma)=a(\sigma^2)+\chi_u(\sigma)\chi_v(\sigma)
 \qquad\text{for }\sigma\in G_\Q\setminus G_K.
\end{equation}
At each $q\mid d$ the square class of $r$ in $\Q_q^\times$ is
$d^{xy}$, where $x=v_q(u)$ and $y=v_q(v)$. In particular,
$r=2^jw$ with $j\in\{0,1\}$.
\end{lemma}
\begin{proof}
Since $3$ ramifies in $K$, we may choose an arithmetic Frobenius
lift $\tau\in D_3\setminus G_K$. Then $\chi_{-1}(\tau)=\chi_d(\tau)=1$,
so $\chi_u(\tau)=\chi_v(\tau)=0$ by \cref{eq:local-characters}.
Moreover $\tau^2 F^{-2}\in I_\nu$, so $R(\tau^2)=-3I$.

Put $n(h)=a(\tau h\tau^{-1})+a(h)$ for $h\in G_K$.
Since $\beta,\gamma$ are invariant under conjugation by $\tau$,
\cref{eq:upperleft} implies that $n$ is additive.
Moreover, since $R(\tau^2)$ is scalar, we have
$n(\tau h\tau^{-1})=n(h)$, and clearly $n(\tau^2)=0$.
These two equalities ensure that
\[
 \xi(h\tau^i)=n(h)+i\qquad\text{for }h\in G_K\text{ and }i\in\{0,1\}
\]
defines an additive character $\xi:G_\Q\to\F_2$.
For $\sigma=h\tau$ we have $\sigma^2=h(\tau h\tau^{-1})\tau^2$.
By \cref{eq:upperleft},
\[
 a(\sigma^2)=n(h)+\beta(h)\gamma(h)+1
            =\xi(\sigma)+\chi_u(\sigma)\chi_v(\sigma).
\]

For $q\nmid2d$, both $I_q$ and $\tau I_q\tau^{-1}$ lie in $G_K$
and $R$ is trivial on them, so $\xi$ is unramified at $q$.
For a real conjugation $s$ we have $\beta(s)=\gamma(s)=0$ since $u,v>0$.
The upper left entry of $R(s)^2=I$ gives
$1\equiv1+8a(s)\pmod{16}$ and hence $a(s)=0$.
Thus $\xi=\chi_r$ for a positive squarefree divisor $r$ of $2d$.

Let $q\mid d$ and $\sigma\in D_q\setminus G_K$. Since $q$ ramifies,
we can choose $h\in D_q\cap G_K$ with the same residue action as
$\sigma$. Then $\sigma^2h^{-2}\in I_q\cap G_K$, so
$R(\sigma^2)=R(h^2)$. Also $\chi_{-1}(h)=\chi_{-1}(\sigma)$ since
$q$ is odd. Using \cref{eq:upperleft,eq:local-characters}, we obtain
\[
 a(\sigma^2)=\beta(h)\gamma(h)=xy\chi_{-1}(\sigma),\qquad
 \chi_u(\sigma)\chi_v(\sigma)=xy(1+\chi_{-1}(\sigma)).
\]
Hence $\chi_r=xy\chi_d$ on $D_q\setminus G_K$ by \cref{eq:outside-square},
and therefore on $D_q$. This gives the asserted square class and
$v_q(r)=xy$, proving the lemma.
\end{proof}

For the proof of the remaining norm condition and for the counting
argument, write $d=ABCD$, where
\begin{equation}\label{eq:four-factors}
 A=w,\qquad B=u/w,\qquad C=v/w,\qquad D=dw/(uv).
\end{equation}
The factors are pairwise coprime since $d$ is squarefree.
We use Jacobi symbols with the convention that a symbol with
denominator one is equal to one.

\begin{lemma}\label{lem:common-norm}
We have $r=2A$ and $2A$ is a norm from $\Q(\sqrt{-d})$.
\end{lemma}
\begin{proof}
We first show that $A\equiv3\pmod4$. The norms $v,u,uv/w^2$ from
$K$ give, respectively, by \cref{eq:local-norm-classes},
\[
 \sym{AC}{B}=\sym{AB}{C}=\sym{BC}{A}=1.
\]
Since $AB\equiv AC\equiv3\pmod4$, we have $B\equiv C\pmod4$.
When we multiply the symbols and apply quadratic reciprocity,
the signs from the pairs $A,B$ and $A,C$ cancel. Thus
$1=\sym{B}{C}\sym{C}{B}=(-1)^{(B-1)(C-1)/4}$.
Hence $B\equiv C\equiv1\pmod4$ and $A\equiv3\pmod4$.

Put $H=d/A$, so $H\equiv3\pmod4$. By \Cref{lem:third-character},
$r=2^jA$ has square class $d$ at $q\mid A$ and is a square at
$q\mid H$. Thus $2^jH$ is a square modulo $A$ and $2^jA$ is a square
modulo $H$. Applying quadratic reciprocity once more gives
\[
 1=\sym{2^jH}{A}\sym{2^jA}{H}
  =-\sym{2}{d}^{j}=(-1)^{j+1}.
\]
Hence $j=1$ and $r=2A$.

By Legendre's theorem \cite[\S18.2 and Theorem~18.3]{Stoll},
$AX^2+HY^2=2Z^2$ has a nontrivial integral solution.
Indeed, the coefficients are squarefree and pairwise coprime,
the two square conditions above with $j=1$ give the tests at the
odd primes, and $A+H\equiv2\pmod8$ since $AH\equiv5\pmod8$ and
$A\equiv H\equiv3\pmod4$. Necessarily $Z\ne0$, and
$(AX+Y\sqrt{-d})/Z$ has norm $2A$.
\end{proof}

\begin{theorem}\label{thm:representation}
Let $K=\Q(\sqrt d)$, where $d>5$ is squarefree,
$d\equiv5\pmod8$ and $3\mid d$.
If there is an obstructing form over $K$, then $d\in\cE$.
\end{theorem}
\begin{proof}
The divisors $u,v$ of \Cref{lem:descent} satisfy $3\mid\gcd(u,v)$
by the calculation at $\nu$, and \Cref{lem:common-norm} gives the
last condition in \cref{eq:norms}.
\end{proof}

\begin{corollary}\label{cor:ramified-three}
If $d\notin\cE$, then the asymptotic FLT holds over $K$.
\end{corollary}
\begin{proof}
A nontrivial solution of \cref{eq:fermat} for sufficiently large
$p$ gives an obstructing form,
contradicting \Cref{thm:representation}.
\end{proof}

\begin{example}\label{ex:incidence}
For $d=21$, the divisor $u$ in \cref{eq:norms} must be $3$ or $21$
since $3\mid u$. By \cref{eq:local-norm-classes}, its square class
at three must be $-21$. However, neither $3/(-21)=-1/7$ nor
$21/(-21)=-1$ is a square in $\Q_3^\times$. Thus $21\notin\cE$.

Let $d=3q$, where $q\equiv23\pmod{24}$ is prime. Put $u=v=3$, so $w=3$. At three, $3/(-d)=-1/q$ and $6/d=2/q$ are
squares in $\Q_3^\times$. Moreover, by quadratic reciprocity,
\[
 \left(\frac3q\right)=\left(\frac6q\right)=1.
\]
Thus Legendre's theorem applied to $3X^2-qY^2=Z^2$ and
$3X^2+qY^2=2Z^2$ gives the two rational norms, the conditions at
two following from $q\equiv7\pmod8$. Hence $3q\in\cE$, in particular
$69\in\cE$.
\end{example}

\section{Density of the exceptional set}\label{sec:analytic}

\begin{proposition}\label{prop:exceptional-count}
The set $\cE$ has relative density zero.
\end{proposition}
\begin{proof}
By \cite[Theorem~10]{FS}, it suffices to show that only $o(X)$
integers $d\le X$ lie in $\cE$.

For $d\in\cE$, write $d=ABCD$ as in \cref{eq:four-factors}. At each
prime $q\mid d$, \cref{eq:norms,eq:local-norm-classes} give, in
$\Q_q^\times/\Q_q^{\times 2}$,
\[
 u=(-d)^{v_q(u)},\qquad v=(-d)^{v_q(v)},\qquad A=2d^{v_q(A)}.
\]
Since $B=u/A$, $C=v/A$ and $D=dA/(uv)$, the three factors $V$
prime to $q$ have classes $\pm2$. Thus the factor containing $q$ and
the residue of $q$ modulo eight determine all three symbols $(V/q)$.
If $q\equiv5\pmod8$, both $2$ and $-2$ are nonsquares, so all four
factors exceed one. Almost every odd $d$ has such a prime divisor
by \cite[Theorem~11]{FS}.

We apply \cite[Lemmas~4.6 and~5.3]{Watkins} to the odd primes modulo
eight. Apart from $o(X)$ exceptions, the odd squarefree $d\le X$ lie
in disjoint boxes with $t\asymp\log\log X$ prime factors
$q_1<\cdots<q_t$. In each box, with their residues modulo eight fixed,
each pattern of the $\binom t2$ symbols $(q_i/q_j)$ for $i<j$ occurs
with frequency $\ll 2^{-\binom t2+o(t)}$, uniformly. Indeed, take
$\kappa_0=4$ and $0<\eta_s<\eta_1<\eta_0/2<1/100$ in Watkins's
notation, so that $k_0k_1\ll(\log t)t^{\eta_1}=o(t)$.

\Needspace{7\baselineskip}
Fix an assignment of the primes to four nonempty factors and mark
the least prime $p_V$ of each factor $V$. For every unmarked $q$,
the three prescribed symbols $(V/q)$ determine $(p_V/q)$ by
multiplicativity once the symbols between unmarked primes are fixed.
By quadratic reciprocity this determines $3(t-4)$ distinct entries of
the pattern. Allowing all assignments, the proportion of admissible
patterns is at most $4^t2^{-3(t-4)}$. Thus the proportion of such
$d$ in each box is $\ll 2^{-t+o(t)}=o(1)$ uniformly, as required.
\end{proof}

\section{Proof of the main theorems}\label{sec:main-proofs}

\begin{proof}[Proof of \Cref{thm:arithmetic}]
The three cases at $3$ follow from
\Cref{cor:split-three,cor:inert-three-flt,cor:ramified-three}.
The density assertion is \Cref{prop:exceptional-count}.
\end{proof}

\begin{proof}[Proof of \Cref{thm:main}]
The family $\cD$ of \cite[Theorem~4]{FS} has relative density $5/6$
and is disjoint from the squarefree $d\equiv5\pmod8$, which have
relative density $1/6$ by \cite[Theorem~10]{FS}. By
\Cref{thm:arithmetic}, removing $\cE\cup\{5\}$ from the latter leaves
a family of the same relative density for which the asymptotic FLT holds.
\end{proof}

\end{document}